\PassOptionsToPackage{unicode}{hyperref}
\PassOptionsToPackage{hyphens}{url}
\documentclass[
  11pt,
]{article}
\usepackage{amsmath,amssymb,amsthm}
\usepackage[numbers,sort&compress]{natbib}
\usepackage{needspace}
\usepackage{iftex}
\ifPDFTeX
  \usepackage[T1]{fontenc}
  \usepackage[utf8]{inputenc}
  \usepackage{lmodern}
  \usepackage{textcomp} 
\else 
  \usepackage{unicode-math} 
  \defaultfontfeatures{Scale=MatchLowercase}
  \defaultfontfeatures[\rmfamily]{Ligatures=TeX,Scale=1}
\fi
\IfFileExists{upquote.sty}{\usepackage{upquote}}{}
\IfFileExists{microtype.sty}{
  \usepackage[]{microtype}
  \UseMicrotypeSet[protrusion]{basicmath} 
}{}
\usepackage{xcolor}
\definecolor{referencemarker}{HTML}{174A7E}
\usepackage[hmargin=1in,top=0.75in,bottom=1in]{geometry}
\usepackage{longtable,booktabs,array}
\usepackage{calc} 
\usepackage{etoolbox}
\makeatletter
\patchcmd\longtable{\par}{\if@noskipsec\mbox{}\fi\par}{}{}
\makeatother
\IfFileExists{footnotehyper.sty}{\usepackage{footnotehyper}}{\usepackage{footnote}}
\makesavenoteenv{longtable}
\usepackage[bottom]{footmisc}
\ifLuaTeX
  \usepackage{selnolig}  
\fi
\IfFileExists{bookmark.sty}{\usepackage{bookmark}}{\usepackage{hyperref}}
\IfFileExists{xurl.sty}{\usepackage{xurl}}{} 
\newtheoremstyle{compactupright}
  {3pt plus 1pt minus 1pt}{3pt plus 1pt minus 1pt}
  {\normalfont}{}{\bfseries}{.}{.5em}
  {\thmname{#1}\thmnumber{ #2}\thmnote{ (#3)}}
\theoremstyle{compactupright}
\newtheorem*{remark}{Remark}

\newcommand{\declarecompactstatementstyle}[2]{%
  \newtheoremstyle{#1}
  {4pt plus 1pt minus 1pt}{2pt plus 1pt minus 1pt}
  {#2\itshape
   \setlength{\abovedisplayskip}{4pt plus 1pt minus 1pt}%
   \setlength{\belowdisplayskip}{4pt plus 1pt minus 1pt}%
   \setlength{\abovedisplayshortskip}{2pt plus 1pt}%
   \setlength{\belowdisplayshortskip}{3pt plus 1pt minus 1pt}}%
  {}{\bfseries\upshape}{.}{.5em}
  {\thmname{##1}\thmnumber{ ##2}\thmnote{ {\normalfont(##3)}}}}
\newcommand{\statementbody}{%
  \linespread{0.93}\selectfont\bfseries\boldmath}
\declarecompactstatementstyle{compacttheorem}{\statementbody}
\theoremstyle{compacttheorem}
\newtheorem{theorem}{Theorem}
\newtheorem{lemma}{Lemma}
\newtheorem{proposition}{Proposition}
\newtheorem{corollary}{Corollary}

\newcommand*{\stackstag}[1]{\href{https://stacks.math.columbia.edu/tag/#1}{#1}}

\makeatletter
\pretocmd{\NAT@citenum}{\color{referencemarker}}{}{}
\patchcmd{\maketag@@@}{\normalfont}{\normalfont\color{referencemarker}}{}{}
\makeatother

\makeatletter
\renewcommand{\@makefnmark}{%
  \hbox{\normalfont\footnotesize\kern0.45em\textcolor{referencemarker}{[\@thefnmark]}}}
\renewcommand{\@makefntext}[1]{%
  \setlength{\parindent}{0pt}%
  \hangindent=2.8em\hangafter=1%
  \noindent\hb@xt@2.8em{\normalfont\textcolor{referencemarker}{[\@thefnmark]}\hfil}#1}
\makeatother

\hypersetup{
  pdftitle={Dimension formula for the representation variety R-SL2(C)(G) of a general cyclically pinched one-relator group},
  pdfauthor={S. Liriano},
  colorlinks=true,
  linkcolor=referencemarker,
  citecolor=referencemarker,
  urlcolor=.}

\title{\bfseries Dimension formula for the representation variety
\texorpdfstring{\(R_{\mathrm{SL}_2(\mathbb C)}(G)\)}{R-SL2(C)(G)}
of a general cyclically pinched one-relator group}
\author{S.~Liriano}
\date{}

\makeatletter
\renewcommand{\@maketitle}{%
  \begingroup
  \centering
  \let\footnote\thanks
  {\LARGE\@title\par}%
  \vspace{0.5em}%
  {\large\begin{tabular}[t]{c}\@author\end{tabular}\par}%
  \ifx\@date\@empty\else
    \vspace{0.3em}{\large\@date\par}%
  \fi
  \endgroup
  \vspace{0.5em}}
\makeatother

\begin{document}
\setlength{\parindent}{1.2em}
\setlength{\parskip}{0pt}
\maketitle

\begin{abstract}
A 1998 formula gives the dimension of the
\(\mathrm{SL}_2(\mathbb C)\)-representation variety \(R(G)\) for groups with a presentation
\(G=\langle X,x\mid w(X)=x^k\rangle\), where \(x\notin X\) and \(k\geq2\).
We extend this formula to cyclically pinched one-relator groups
\(G=\langle\mathcal A,\mathcal B\mid W(\mathcal A)=V(\mathcal B)\rangle\),
where \(W\) and \(V\) are arbitrary nontrivial words on disjoint sets of generators.
Theorem~\ref{thm:dimension-formula} gives \(\dim R(G)\) as the maximum of
\(3(|\mathcal A|+|\mathcal B|-1)\) and the dimensions of the nonempty
fibers where the common value is \(I\) or \(-I\).
Theorem~\ref{thm:central-fiber-singularities} and Proposition~\ref{prop:full-dimensional-components} give local and componentwise criteria for singularities of these fibers to persist in the representation variety. Theorem~\ref{thm:central-fiber-homology} shows that inclusion of the central fibers induces an isomorphism on integral homology in every degree above \(3(|\mathcal A|+|\mathcal B|-1)\), and an injection in that degree. For the family of fully residually free one-relator groups
\(G_m=\langle a,b,c,d\mid [a^m,b^3]=[c^m,d^3]\rangle\), \(m>2\),
we show that \(R(G_m)\) has dimension ten and tenth Betti number \((3m-1)^2\). Its first two singular loci have dimensions nine and eight, respectively, and its third has at least \(4(m-1)^2\) irreducible components of dimension six. For the parafree group \(H=\langle a,b,c\mid a^2b^3=c^5\rangle\) of rank two and deviation one, we determine the two nonempty iterated singular loci of \(R(H)\) and compute the integral homology of its second singular locus. Homology is computed in the Euclidean topology.
\end{abstract}


\section{Introduction}\label{introduction}

Let \(w\) be a nontrivial freely reduced word in the free group
\(F_n=\langle x_1,\ldots,x_n\rangle\) of rank \(n\), and let \(A\) be an
algebraic group over an algebraically closed field \(F\),\footnote{The
following observation holds in far greater generality, but for our present
purposes we assume that \(F\) is algebraically closed.}
with identity \(1_A\).
Substitution defines the \emph{word map}
\[
E_w\colon A^n\longrightarrow A,\qquad
(a_1,\ldots,a_n)\longmapsto w(a_1,\ldots,a_n).
\]
This map is regular since multiplication and inversion in \(A\) are
regular. A choice of images for the generators determines a homomorphism
from \(F_n\) to \(A\). It factors through the one-relator group
\(G_w=\langle x_1,\ldots,x_n\mid w=1\rangle\) precisely when the chosen
tuple lies in the fiber over \(1_A\). Thus the representation variety of \(G_w\) is
\[
R_A(G_w)=\operatorname{Hom}(G_w,A)=E_w^{-1}(1_A),
\]
where we give the fiber its reduced structure and the Zariski topology
\cite{larsenWordMaps,liriano1997}.

We now take \(M=\mathrm{SL}_2(\mathbb C)\) and write
\(R(G)=R_M(G)\). Every free group of countable rank embeds in \(M\).
Indeed, Sanov's subgroup of \(\mathrm{SL}_2(\mathbb Z)\) is freely
generated by two matrices \(U,V\) \cite{sanov1947}, and the conjugates
\(U^j V U^{-j}\), \(j\in\mathbb Z\), freely generate a subgroup of
countably infinite rank. In particular, every nontrivial
relator cuts out a proper closed subvariety of \(R(F_n)=M^n\)
\cite[p.~354]{liriano1997}.

An isomorphism of finitely generated groups induces, by word
substitution, an isomorphism of their representation varieties.
We thus can deploy topological invariants of these varieties
in the study of their corresponding groups. We apply this observation to the one-relator groups
that Gilbert Baumslag, in 1974, called \emph{cyclically pinched}
\cite[p.~75]{baumslag1974}.\footnote{Our investigation of the historical
record shows he was the first mathematician to use the term
\textquotedblleft cyclically pinched\textquotedblright, but we are open
to correction.} Such a group has a presentation
\[
G=\langle\mathcal A,\mathcal B\mid W(\mathcal A)=V(\mathcal B)\rangle,
\qquad |\mathcal A|=m,\quad |\mathcal B|=n,
\]
where \(\mathcal A\) and \(\mathcal B\) are disjoint sets of generators
and \(W\) and \(V\) are nontrivial words in the respective free groups.
The identity fiber \(R(G)=E_{WV^{-1}}^{-1}(I)\) consists of the pairs
of matrix tuples
\((\mathbf A,\mathbf B)\) satisfying \(E_W(\mathbf A)=E_V(\mathbf B)\).
Recording this common value defines a map \(\pi\colon R(G)\to M\).
We call \(S_+=\pi^{-1}(I)\) and \(S_-=\pi^{-1}(-I)\) the central fibers.

Theorem~\ref{thm:dimension-formula} expresses \(\dim R(G)\) in terms of \(m,n\) and the dimensions
of the nonempty central fibers. It extends Liriano's 1998 formula for groups with presentations of the form
\(G=\langle x_1,\ldots,x_n,y\mid w(x_1,\ldots,x_n)=y^q\rangle\),
where \(q\geq2\) \cite{liriano1998}.
Theorem~\ref{thm:central-fiber-singularities} gives a local dimension criterion for a singular point of
a central fiber to remain singular in \(R(G)\). Theorem~\ref{thm:central-fiber-homology} shows that
the inclusion \(S_+\cup S_-\hookrightarrow R(G)\) induces an
injection on integral homology in degree \(3(m+n-1)\) and an
isomorphism in every higher degree.

Our first example applies all three theorems to the family
\(G_m=\langle a,b,c,d\mid[a^m,b^3]=[c^m,d^3]\rangle\), \(m>2\).
These fully residually free doubles have ten-dimensional representation
varieties. The rank of \(H_{10}(R(G_m);\mathbb Z)\) is \((3m-1)^2\)
and distinguishes the groups up to isomorphism. By Proposition~\ref{prop:singular-loci-of-doubles},
the number of six-dimensional components of the third singular locus
is unbounded as \(m\) varies.
The next example has a seven-dimensional representation variety.
We then turn to \(H=\langle a,b,c\mid a^2b^3=c^5\rangle\), a parafree group
of rank two and deviation one. The representation variety \(R(H)\) has
dimension six. Its first singular locus has dimension five, and its second
is a disjoint union of sixteen smooth affine quadric surfaces.
The third singular locus is empty.
We compute the integral homology of the second singular locus. The
last example applies Theorem~\ref{thm:central-fiber-homology} to the \((3,5)\) torus-knot group.

\subsection{\textit{Paper layout and notation}}

Sections~\ref{dimension-formula}, \ref{central-fiber-singularities},
and~\ref{integral-homology} prove the dimension formula and its
reducibility corollary, the singularity criteria, and the homology
theorem, respectively, and Section~\ref{examples-computations}
presents the four examples.

We work with reduced complex affine varieties.\footnote{A variety is reduced if its coordinate ring has no nonzero
nilpotent elements.} We write \(\operatorname{Sing}(X)\) for the singular
locus of \(X\). We define the iterated singular loci recursively by
\[
\operatorname{Sing}^{0}(X)=X,\qquad
\operatorname{Sing}^{j+1}(X)
=\operatorname{Sing}\!\left(\operatorname{Sing}^{j}(X)\right)
\quad (j\geq 0).
\]
At each step we give the singular locus its reduced structure.

We write \(H_k(X;\mathbb Z)\) for ordinary singular
homology with integer coefficients in the Euclidean topology.
We use \(\simeq\) for homotopy equivalence and write \(R:=R(G)\)
when the group is fixed.
The notation \(\dim X\) means Krull dimension, which equals
complex dimension \cite[Theorem 4.37, Proposition 5.53, and
Aside 5.56(b)]{milneAG}. Closures are Zariski closures unless specified
otherwise. Further notation is introduced where it is used.

\section{The dimension formula}
\label{dimension-formula}

We prove Theorem~\ref{thm:dimension-formula} by separating representations according to whether
the common value of the defining words is central. The variety \(M\) is
irreducible of dimension \(3\), and its center is \(\{I,-I\}\).

Let \(\mathcal A=\{a_1,\ldots,a_m\}\) and \(\mathcal B=\{b_1,\ldots,b_n\}\).
The word-evaluation maps
\[
E_W:M^m\longrightarrow M,\qquad E_V:M^n\longrightarrow M
\]
substitute matrices for the generators. For tuples
\(\mathbf A=(A_1,\ldots,A_m)\in M^m\) and
\(\mathbf B=(B_1,\ldots,B_n)\in M^n\), we have
\[
R(G)=\{(\mathbf A,\mathbf B):E_W(\mathbf A)=E_V(\mathbf B)\}.
\]
The central fibers are the products
\(S_\varepsilon=E_W^{-1}(\varepsilon I)\times
E_V^{-1}(\varepsilon I)\), where \(\varepsilon\in\{1,-1\}\).
We abbreviate \(S_1\) and \(S_{-1}\) by \(S_+\) and \(S_-\),
and use the same sign convention for other indexed fibers.

\Needspace{5\baselineskip}
\begin{lemma}\label{lem:noncentral-word-fibers}
Let \(M=\mathrm{SL}_2(\mathbb C)\) and let \(E_U:M^r\to M\) be the
word map of a nontrivial word \(U\) in the free group of rank \(r\ge1\).
For every \(g\in E_U(M^r)\setminus\{I,-I\}\),
\begin{equation}
\dim E_U^{-1}(g)=3r-3.
\label{noncentral-fiber-dimension}
\end{equation}
\end{lemma}

\begin{proof}
Borel's theorem states that \(E_U\) is dominant, meaning that its image
is Zariski-dense in \(M\). It does not assert surjectivity.\footnote{For a statement and proof, see \cite[Theorem 1]{larsenWordMaps}.
Larsen acknowledges Borel's earlier proof \cite{borel1983}.}
Consequently, the regular function
\(f=\operatorname{tr}\circ E_U:M^r\longrightarrow\mathbb C\)
is nonconstant. Fix
\(g\in\operatorname{Im}(E_U)\setminus\{I,-I\}\), and put
\(t=\operatorname{tr}(g)\). The nonempty level set \(Z_t=f^{-1}(t)\)
is defined on the irreducible variety \(M^r\) by the single nonzero
equation \(f-t=0\). Every irreducible component of \(Z_t\) therefore
has dimension \(3r-1\).\footnote{This is the hypersurface dimension consequence of Krull's
principal ideal theorem. The same assertion follows from the
fiber-dimension theorem for a nonconstant map to the affine line;
see \cite[Tag~\stackstag{0B2L}, part~(2)(d)]{stacksProject}.}

Let \(\mathcal O_g\) denote the conjugacy class of \(g\) in \(M\).
By Jordan normal form, all noncentral matrices of trace \(t\) are conjugate
in \(\mathrm{GL}_2(\mathbb C)\). Given a conjugating matrix \(P\), choose
\(\lambda\in\mathbb C\) with \(\lambda^2=(\det P)^{-1}\). Then
\(\lambda P\in M\) induces the same conjugation, so all these matrices
belong to \(\mathcal O_g\). Thus
\[
T:=E_U^{-1}(\mathcal O_g)
=Z_t\setminus E_U^{-1}(\{I,-I\})
\]
is a nonempty open subset of \(Z_t\), and
\begin{equation}
\dim T=3r-1.
\label{trace-level-dimension}
\end{equation}

Word evaluation respects simultaneous conjugation:
\[
E_U(hX_1h^{-1},\ldots,hX_rh^{-1})
=hE_U(X_1,\ldots,X_r)h^{-1}.
\]
It follows that the map
\[
\Phi:M\times E_U^{-1}(g)\longrightarrow T,
\qquad (h,\mathbf X)\longmapsto h\mathbf Xh^{-1},
\]
is surjective. Here conjugation is applied to every entry of the tuple.
For a fixed \(\mathbf Y\in T\), the possible matrices \(h\) satisfy
\(hgh^{-1}=E_U(\mathbf Y)\), and \(\mathbf X\) is then uniquely
determined by \(\mathbf X=h^{-1}\mathbf Yh\). Hence the fiber of
\(\Phi\) over \(\mathbf Y\) is isomorphic to a coset of
\(C_M(g)\).

For a noncentral matrix \(g\), this centralizer has dimension \(1\).
Indeed, if \(g\) has distinct eigenvalues, its centralizer is conjugate
to the diagonal subgroup
\(\left\{\left(\begin{smallmatrix}z&0\\0&z^{-1}\end{smallmatrix}\right)
:z\in\mathbb C^*\right\}\).
Otherwise \(g\) is conjugate to
\(J_\varepsilon=\left(\begin{smallmatrix}\varepsilon&1\\0&\varepsilon\end{smallmatrix}\right)\),
\(\varepsilon\in\{1,-1\}\).
Direct calculation gives
\[
C_M(J_\varepsilon)
=\left\{\left(\begin{smallmatrix}s&u\\0&s\end{smallmatrix}\right)
:s\in\{1,-1\},\ u\in\mathbb C\right\}.
\]
The fiber-dimension theorem applied to \(\Phi\), together with
\eqref{trace-level-dimension}, now gives
\[
3+\dim E_U^{-1}(g)=\dim T+1=3r.
\]
This proves \eqref{noncentral-fiber-dimension}.\footnote{For the fiber-dimension and product-dimension results used
here and below, see \cite[Tags \stackstag{0B2L} and \stackstag{0B2M}]{stacksProject}.}
\end{proof}

\begin{theorem}\label{thm:dimension-formula}
Let \(G=\langle\mathcal A,\mathcal B\mid W(\mathcal A)=V(\mathcal B)\rangle\),
where the disjoint generating sets have sizes \(m,n\ge1\) and \(W,V\) are
nontrivial words in the respective free groups. In \(R(G)=\operatorname{Hom}(G,\mathrm{SL}_2(\mathbb C))\), put
\(S_\varepsilon=E_W^{-1}(\varepsilon I)\times E_V^{-1}(\varepsilon I)\) for \(\varepsilon=\pm1\).
Then, omitting any empty central fiber from the maximum,
\begin{equation}
\dim R(G)=\max\bigl\{3(m+n-1),\dim S_+,\dim S_-\bigr\}.
\label{dimension-formula-equation}
\end{equation}
\end{theorem}

\begin{proof}
Put \(R=R(G)\) and consider the regular map
\[
\pi:R\longrightarrow M,
\qquad
\pi(\mathbf A,\mathbf B)=E_W(\mathbf A)=E_V(\mathbf B).
\]
For every \(g\in M\), its fiber is
\begin{equation}
\pi^{-1}(g)=E_W^{-1}(g)\times E_V^{-1}(g).
\label{common-value-fiber}
\end{equation}
In particular, this fiber is nonempty precisely when
\(g\in\operatorname{Im}(E_W)\cap\operatorname{Im}(E_V)\).

Put
\[
R_{\mathrm{nc}}:=\pi^{-1}\!\bigl(M\setminus\{I,-I\}\bigr)
=R\setminus(S_+\cup S_-).
\]
Here ``noncentral'' refers to the common word value, not to the entire
image of the representation.
For every noncentral \(g\) in both word-map images,
Lemma~\ref{lem:noncentral-word-fibers} and \eqref{common-value-fiber} give
\begin{equation}
\dim\pi^{-1}(g)
=(3m-3)+(3n-3)=3(m+n-2).
\label{noncentral-product-dimension}
\end{equation}

We next check the dimension of the common image. Borel's theorem makes
each word-map image Zariski-dense in \(M\). By Chevalley's theorem
these images are constructible, so each contains a nonempty
Zariski-open subset.\footnote{Chevalley's theorem states that the image of a constructible
set under a morphism of finite type is constructible; see
\cite[Tag~\stackstag{054K}]{stacksProject}.
A dense constructible subset of
an irreducible variety contains a nonempty open subset.}
Choose such subsets \(O_W\subseteq\operatorname{Im}(E_W)\) and
\(O_V\subseteq\operatorname{Im}(E_V)\).
Because \(M\) is irreducible of dimension \(3\), the set
\(O=(O_W\cap O_V)\setminus\{I,-I\}\)
is nonempty and open in \(M\), and has dimension \(3\).
It is contained in \(\pi(R_{\mathrm{nc}})\).

Put \(d=3(m+n-2)\). For each irreducible component \(C\) of
\(R_{\mathrm{nc}}\), let \(Z_C=\overline{\pi(C)}\subseteq M\) and put
\(e_C=\dim C-\dim Z_C\). Over a nonempty open subset of \(Z_C\),
the fibers of \(C\to Z_C\) are nonempty of dimension \(e_C\)
\cite[Tags \stackstag{0B2L} and \stackstag{05F7}]{stacksProject}. Each lies in a fiber
of dimension \(d\) by \eqref{noncentral-product-dimension}. Hence
\(\dim C=\dim Z_C+e_C\leq 3+d\).

For the reverse bound, shrink \(O\) to a nonempty open subset disjoint
from every proper \(Z_C\) and on which each component with \(Z_C=M\)
has fibers of dimension \(e_C\). This is possible because there are
only finitely many components and \(O\) is irreducible. For \(g\) in
this open subset, \(\pi^{-1}(g)\) is the union of the fibers
\(C\cap\pi^{-1}(g)\) over the components with \(Z_C=M\).
Thus \(d=\max_{Z_C=M}e_C\), and one of these components has
dimension \(3+d\). Hence
\begin{equation}
\dim R_{\mathrm{nc}}=3(m+n-1).
\label{noncentral-total-dimension}
\end{equation}
No surjectivity of either word map has been assumed.

Finally, \eqref{common-value-fiber} gives
\(\pi^{-1}(I)=S_+\) and \(\pi^{-1}(-I)=S_-\).
Thus we have, as a disjoint union of locally closed subsets,
\[
R=R_{\mathrm{nc}}\sqcup S_+\sqcup S_-.
\]
The dimension of a finite union of locally closed subsets is the
maximum of their dimensions. Combining this with
\eqref{noncentral-total-dimension} proves
\eqref{dimension-formula-equation}.\footnote{Notice that Lemma~\ref{lem:noncentral-word-fibers} already
covers the noncentral matrices of trace \(2\) or \(-2\). Thus parabolic
values require no extra term in the dimension formula; only \(I\) and
\(-I\) need separate consideration.}
\end{proof}

\begin{corollary}[reducibility]\label{cor:reducibility}
If \(\dim S_\varepsilon\ge 3(m+n-1)\) for some \(\varepsilon=\pm1\),
then \(R(G)\) is reducible. In particular, \(R(G)\) is reducible whenever
\(\dim R(G)>3(m+n-1)\).
\end{corollary}

\begin{proof}
Put \(R=R(G)\) and
\(d_0=3(m+n-1)\). The proof of Theorem~\ref{thm:dimension-formula} shows that
\(R_{\mathrm{nc}}\) is a nonempty open subset of \(R\) of dimension
\(d_0\). If \(R\) were irreducible, this would imply
\(\dim R=d_0\). But \(S_\varepsilon\) is a proper closed
subset of \(R\), since it is disjoint from \(R_{\mathrm{nc}}\).
It would therefore have dimension strictly less than \(d_0\),
contrary to the hypothesis. The final assertion follows from
Theorem~\ref{thm:dimension-formula}.
\end{proof}

\section{Singularities in central fibers}
\label{central-fiber-singularities}

In this section all varieties have their reduced structure and all
points are complex points. For a variety \(V\) and \(p\in V\), write
\(T_pV\) for the Zariski tangent space. We use the facts that a closed
immersion induces an injection on tangent spaces, and that \(p\) is
singular precisely when \(\dim T_pV>\dim_p V\).\footnote{See \cite[Tag~\stackstag{00TS}]{stacksProject} for the tangent-space
criterion. At a closed point, local dimension is the maximum of the
dimensions of the irreducible components through that point; see
\cite[Tag~\stackstag{0A21}]{stacksProject}.}

\begin{lemma}[singularities of a product]\label{lem:product-singularities}
For nonempty complex affine varieties \(X,Y\), the singular locus of
\(X\times Y\) is \((\operatorname{Sing}(X)\times Y)\cup(X\times\operatorname{Sing}(Y))\).
\end{lemma}

\begin{proof}
At a complex point \((x,y)\),
\[
T_{(x,y)}(X\times Y)\cong T_xX\oplus T_yY,
\qquad
\dim_{(x,y)}(X\times Y)=\dim_xX+\dim_yY.
\]
The difference between tangent-space dimension and local dimension
for the product is therefore the sum of those differences for its factors.
Both are nonnegative. Their sum is positive
precisely when at least one factor is singular at the corresponding
point. This proves the formula.\footnote{For tangent spaces and dimensions of products, see
\cite[Tags \stackstag{0BEB} and \stackstag{0B2M}]{stacksProject}.}
\end{proof}

\begin{lemma}[local dimension criterion]\label{lem:local-dimension}
Let \(S\) be a closed subvariety of a complex affine variety \(R\).
If a complex point \(p\) is singular in \(S\) and \(\dim_p S=\dim_p R\),
then \(p\) is singular in \(R\).
\end{lemma}

\begin{proof}
The inclusion induces \(T_pS\hookrightarrow T_pR\).
If \(p\) is singular in \(S\), then
\[
\dim T_pR\ge\dim T_pS>\dim_pS=\dim_pR,
\]
so \(p\) is singular in \(R\).
\end{proof}

\begin{theorem}[local singularity criterion]\label{thm:central-fiber-singularities}
Let \(R\) be the \(\mathrm{SL}_2(\mathbb C)\)-representation variety of a cyclically
pinched presentation with defining words \(W,V\). Fix \(\varepsilon=\pm1\) and suppose the
central fiber \(S_\varepsilon=X_\varepsilon\times Y_\varepsilon\) is nonempty,
where \(X_\varepsilon=E_W^{-1}(\varepsilon I)\) and \(Y_\varepsilon=E_V^{-1}(\varepsilon I)\).

\noindent\textup{(a)}\enspace Every complex point \(p\in\operatorname{Sing}(S_\varepsilon)\) with \(\dim_p S_\varepsilon=\dim_p R\)
belongs to \(\operatorname{Sing}(R)\). Hence \(\dim\operatorname{Sing}(R)\ge\dim L\)
for every nonempty locally closed \(L\subseteq\operatorname{Sing}(S_\varepsilon)\)
on which these local dimensions agree.

\noindent\textup{(b)}\enspace If every irreducible component of \(S_\varepsilon\) has dimension \(D=\dim R\), then
\(\operatorname{Sing}(S_\varepsilon)\subseteq\operatorname{Sing}(R)\).
If also \(\varnothing\ne\operatorname{Sing}(X_\varepsilon)\) has dimension \(d\), then~\({\dim\operatorname{Sing}(R)\ge d+\dim Y_\varepsilon}\).
The same bound holds with the factors interchanged.
\end{theorem}

\begin{proof}
The central fiber \(S_\varepsilon\) is closed in \(R\): it is
the inverse image of \(\varepsilon I\) under the regular common-value
map \(\pi\) used in Theorem~\ref{thm:dimension-formula}. Lemma~\ref{lem:local-dimension} proves the pointwise
assertion. It also gives \(L\subseteq\operatorname{Sing}(R)\),
and hence the dimension bound for \(L\).

If every irreducible component of \(S_\varepsilon\) has dimension
\(D=\dim R\), then at every point \(p\in S_\varepsilon\),
\(D=\dim_p S_\varepsilon\le\dim_p R\le D\).
The required equality of local dimensions therefore holds everywhere
on \(S_\varepsilon\).
Finally, Lemma~\ref{lem:product-singularities} gives
\(\operatorname{Sing}(X_\varepsilon)\times Y_\varepsilon
\subseteq\operatorname{Sing}(S_\varepsilon)\),
and therefore
\[
\dim\operatorname{Sing}(R)
\ge\dim\bigl(\operatorname{Sing}(X_\varepsilon)\times
Y_\varepsilon\bigr)=d+\dim Y_\varepsilon.
\]
The other bound
follows by interchanging the factors.
\end{proof}

\begin{proposition}[components of dimension \(D\)]\label{prop:full-dimensional-components}
Let \(R\) be the \(\mathrm{SL}_2(\mathbb C)\)-representation variety of a
cyclically pinched presentation with defining words \(W,V\). For \(\varepsilon=\pm1\), put
\(X_\varepsilon=E_W^{-1}(\varepsilon I)\),
\(Y_\varepsilon=E_V^{-1}(\varepsilon I)\), and
\(S_\varepsilon=X_\varepsilon\times Y_\varepsilon\).
If \(Z\) is an irreducible component of \(S_\varepsilon\) of dimension \(D=\dim R\), then~\({\operatorname{Sing}(Z)\subseteq\operatorname{Sing}(S_\varepsilon)\cap Z
\subseteq\operatorname{Sing}(R)}\).
Thus \(\dim\operatorname{Sing}(R)\ge\dim L\) for every nonempty locally closed
\(L\subseteq\operatorname{Sing}(S_\varepsilon)\cap Z\).
If \(Z=X_0\times Y_0\) for irreducible components \(X_0\subseteq X_\varepsilon\),
\(Y_0\subseteq Y_\varepsilon\) with \(\dim X_0+\dim Y_0=D\), then
\(\dim\operatorname{Sing}(R)\ge\dim L_X+\dim Y_0\) for every nonempty locally
closed \(L_X\subseteq\operatorname{Sing}(X_\varepsilon)\cap X_0\).
The same bound holds with the factors interchanged.
\end{proposition}

\begin{proof}
For every \(p\in Z\), the dimension hypothesis gives
\[
D=\dim_p Z\le\dim_p S_\varepsilon\le\dim_p R\le D.
\]
Thus \(\dim_p S_\varepsilon=\dim_p R=D\), and Theorem~\ref{thm:central-fiber-singularities} applies
at every point of \(\operatorname{Sing}(S_\varepsilon)\cap Z\).
This proves the inclusion and the dimension bound for \(L\).
Moreover, if \(p\in\operatorname{Sing}(Z)\), then the injection
\(T_pZ\hookrightarrow T_pS_\varepsilon\) gives
\[
\dim T_pS_\varepsilon\ge\dim T_pZ>D=\dim_p S_\varepsilon,
\]
so \(p\in\operatorname{Sing}(S_\varepsilon)\cap Z\).
For the product assertion,
\(L_X\times Y_0\subseteq
\operatorname{Sing}(S_\varepsilon)\cap Z\).
Applying the first part and taking dimensions proves the stated bound.
\end{proof}

The practical use of Proposition~\ref{prop:full-dimensional-components} is to identify a family \(L\)
inside the singular locus of a central fiber and on a component of
dimension \(D\). Its dimension then supplies a lower bound for
\(\dim\operatorname{Sing}(R)\). In applications, \(Z\) itself may
be smooth: the proposition concerns
\(\operatorname{Sing}(S_\varepsilon)\cap Z\), which may contain
points where other components of the central fiber meet \(Z\).

\section{Integral homology}
\label{integral-homology}

We show that the central fibers carry the homology in the degrees
specified by Theorem~\ref{thm:central-fiber-homology}, using the affine homology bound and the
Mayer--Vietoris sequence. We abbreviate \(H_k(X;\mathbb Z)\) to
\(H_k(X)\) in the proofs.

These homology groups are invariants of the group: a group isomorphism
induces algebraic isomorphisms of the representation varieties and their
successive singular loci. Although the Zariski topology is coarser,
this poses no difficulty for Euclidean homology, since an algebraic
isomorphism and its inverse are Euclidean-continuous. They therefore
induce isomorphisms on integral homology.\footnote{For the Euclidean topology on complex varieties, see
\cite[Section 7g, p.~173]{milneAG}; for invariance of singular homology, see
\cite[Section 2.1]{hatcher2002}.}

\begin{theorem}\label{thm:central-fiber-homology}
Let \(G=\langle\mathcal A,\mathcal B\mid W(\mathcal A)=V(\mathcal B)\rangle\),
where the disjoint generating sets have sizes \(m,n\ge1\) and \(W,V\) are
nontrivial words in the respective free groups. Put \(R=\operatorname{Hom}(G,\mathrm{SL}_2(\mathbb C))\),
\(d_0=3(m+n-1)\), and
\(S_\pm=E_W^{-1}(\pm I)\times E_V^{-1}(\pm I)\), with matching signs.
The inclusions \(i_\pm:S_\pm\hookrightarrow R\) induce the map
\[
(i_+)_*+(i_-)_*:
H_k(S_+;\mathbb Z)\oplus H_k(S_-;\mathbb Z)\longrightarrow H_k(R;\mathbb Z),
\]
which is an isomorphism for \(k>d_0\) and is injective for \(k=d_0\).
It sends \((\xi_+,\xi_-)\) to \((i_+)_*(\xi_+)+(i_-)_*(\xi_-)\).
An empty central fiber contributes the zero group.

In particular, if \(D=\dim R>d_0\), this map is an isomorphism in
degree \(D\) and is injective in degree \(D-1\). It is also an
isomorphism in degree \(D-1\) when \(D\ge d_0+2\).
\end{theorem}

\newpage
\begin{lemma}[the noncentral part and its closure]\label{lem:noncentral-closure}
Let \(R\) be the \(\mathrm{SL}_2(\mathbb C)\)-representation variety of a
cyclically pinched presentation on disjoint sets of \(m\) and \(n\) generators.
Let \(S=S_+\cup S_-\) be the union of the fibers with common word value
\(I\) or \(-I\), and let \(T\) be the Zariski closure of
\(R_{\mathrm{nc}}=R\setminus S\) in \(R\).
Then \(R=S\cup T\), \(\dim T=d_0=3(m+n-1)\), and
\(\dim C\le d_0-1\) whenever \(C=S\cap T\) is nonempty.
\end{lemma}

\begin{proof}
The proof of Theorem~\ref{thm:dimension-formula} establishes that \(\dim R_{\mathrm{nc}}=d_0\).
Taking the Zariski closure preserves the dimension of a locally closed
set, so \(\dim T=d_0\). Since \(R_{\mathrm{nc}}\subseteq T\) and
\(R=S\cup R_{\mathrm{nc}}\), we also have \(R=S\cup T\).

Write \(T=T_1\cup\cdots\cup T_r\) as the union of its irreducible
components. Since \(R_{\mathrm{nc}}\) is open and dense in \(T\), it meets every
\(T_j\). Thus \(T_j\cap S\) is a proper closed subset of \(T_j\).
Whenever this intersection is nonempty,
\(\dim(T_j\cap S)<\dim T_j\le d_0\).
Taking the maximum over the finitely many components gives
\(\dim C\le d_0-1\).
\end{proof}

\begin{lemma}[affine homology bound]\label{lem:affine-homology}
If \(X\) is a complex affine variety of complex dimension \(d\), possibly
singular, then \(H_k(X;\mathbb Z)=0\) for every \(k>d\).
\end{lemma}

\begin{proof}
The Andreotti--Frankel--Hamm theorem states that \(X\) has the homotopy
type of a CW complex \(K\) of real dimension at most \(d\), including
when \(X\) is singular.\footnote{For the statement, including singular
spaces, and its attribution to Hamm \cite[Satz 1]{hamm1983}, see
\cite[Section 1.1.1, pp.~2757--2758]{benoist2025}.
For background on stratified Morse theory, see
\cite{goreskyMacpherson1988}.}
Its cellular chain groups vanish in degrees greater than \(d\).
Homotopy invariance therefore gives \(H_k(X)\cong H_k(K)=0\)
for \(k>d\).
\end{proof}

\begin{lemma}[Mayer--Vietoris for closed algebraic subsets]\label{lem:closed-mayer-vietoris}
Let \(X=X_1\cup X_2\) be a complex affine variety covered by two
closed algebraic subsets. In integral singular homology there is an exact sequence
\[
\cdots\to H_k(X_1\cap X_2)\to H_k(X_1)\oplus H_k(X_2)
\to H_k(X)\to H_{k-1}(X_1\cap X_2)\to\cdots,
\]
in which the map to \(H_k(X)\) is the sum of the two inclusion-induced maps.
\end{lemma}

\begin{proof}
Viewing the complex coordinates as real coordinates, the simultaneous
triangulation theorem gives a triangulation of \(X\) in which
\(X_1\), \(X_2\), and their intersection are subcomplexes.\footnote{See \cite[Theorem 1, pp.~463--464]{lojasiewicz1964}.
Compatibility makes each selected subset a union of open simplices;
closedness ensures that it contains their faces, making it a subcomplex.
This justifies applying Mayer--Vietoris in the Euclidean topology
to this closed algebraic cover.}
Write these as \(K=K_1\cup K_2\) and \(K_1\cap K_2\).
The simplicial chain complexes \(C^\Delta_\bullet(-;\mathbb Z)\)
fit into the short exact sequence
\[
0\longrightarrow C^\Delta_\bullet(K_1\cap K_2;\mathbb Z)
\xrightarrow{\;\alpha\;}
C^\Delta_\bullet(K_1;\mathbb Z)\oplus C^\Delta_\bullet(K_2;\mathbb Z)
\xrightarrow{\;\beta\;}
C^\Delta_\bullet(K;\mathbb Z)\longrightarrow0,
\]
where \(\alpha(c)=(c,-c)\) and \(\beta(a,b)=a+b\).
Indeed, every simplex of \(K\) belongs to at least one of the two
subcomplexes, and the chains belonging to both are exactly the chains
on their intersection.

The associated long exact sequence in homology gives the stated
sequence, because simplicial and singular homology agree.\footnote{See \cite[Theorems 2.16 and 2.27]{hatcher2002}.
See also the discussion of Mayer--Vietoris for subcomplexes in the
Appendix, p.~523.}
\end{proof}

\begin{proof}[\normalfont\scshape Proof of Theorem~\ref{thm:central-fiber-homology}]
Put \(S=S_+\cup S_-\),
\(T=\overline{R_{\mathrm{nc}}}^{\,\mathrm{Zar}}\), and \(C=S\cap T\).
By Lemma~\ref{lem:noncentral-closure}, \(R=S\cup T\), \(\dim T=d_0\), and
\(\dim C\le d_0-1\) when \(C\ne\varnothing\).
Both \(T\) and \(C\) are closed
subvarieties of the affine variety \(R\), so they are affine.

For \(k>d_0\), Lemma~\ref{lem:affine-homology} gives
\[
H_k(T)=0,\qquad H_k(C)=0,\qquad H_{k-1}(C)=0.
\]
These vanishings also hold when \(C=\varnothing\).
By Lemma~\ref{lem:closed-mayer-vietoris}, the Mayer--Vietoris sequence for \(R=S\cup T\)
therefore reduces in this degree to
\[
0\longrightarrow H_k(S)\longrightarrow H_k(R)\longrightarrow0.
\]
Thus inclusion induces an isomorphism \(H_k(S)\cong H_k(R)\).

In degree \(d_0\), Lemma~\ref{lem:affine-homology} gives \(H_{d_0}(C)=0\), so the
same sequence gives an injection
\[
H_{d_0}(S)\oplus H_{d_0}(T)\hookrightarrow H_{d_0}(R).
\]
Restricting to the first summand proves the required injection.

Finally, \(S_+\) and \(S_-\) are disjoint subsets of \(S\), each both open and closed,
so \(S=S_+\sqcup S_-\) is a topological disjoint union. Consequently,
\(H_k(S)\cong H_k(S_+)\oplus H_k(S_-)\)
for every \(k\). Under this identification, the maps just obtained are
exactly \((i_+)_*+(i_-)_*\). The degree-\(D\) and degree-\((D-1)\)
conclusions follow because \(D>d_0\) implies \(D-1\ge d_0\).
If \(D\ge d_0+2\), then \(D-1>d_0\), giving an isomorphism
in that degree as well.
\end{proof}

\section{Examples and computations}
\label{examples-computations}
We identify vectors with traceless matrices and fix the quadratic form by
\[
\begin{gathered}
\iota:\mathbb C^3\longrightarrow\mathfrak{sl}_2(\mathbb C),
\qquad \iota(x,y,z)=\left(\begin{smallmatrix}x&y\\z&-x\end{smallmatrix}\right),\\[4pt]
q(x,y,z):=x^2+yz=-\det\iota(x,y,z),\qquad Q:=q^{-1}(1).
\end{gathered}
\]
A fixed-trace conjugacy class in \(M\) with trace different from
\(\pm2\) is isomorphic to the smooth surface \(Q\).
For odd \(r\ge3\), the root variety
\(\Omega_r^\varepsilon=\{U\in M:U^r=\varepsilon I\}\),
\(\varepsilon=\pm1\), is the disjoint union of \(\{\varepsilon I\}\)
and \((r-1)/2\) such classes: its matrices are diagonalizable,
and the noncentral eigenvalues occur in reciprocal pairs
\cite{liriano1999}. We use \(Q\simeq S^2\) and
\(M\simeq S^3\) to compute homology.\footnote{A linear change of
coordinates identifies \(Q\) with \(\{z_1^2+z_2^2+z_3^2=1\}\).
The map \((n,v)\mapsto\sqrt{1+|v|^2}\,n+iv\) identifies \(TS^2\)
with this quadric; contracting \(v\) retracts it onto \(S^2\).
Polar decomposition similarly retracts \(M\) onto
\(\mathrm{SU}_2\cong S^3\).}

\subsection{\textit{A family of fully residually free groups}}
\label{example-commutator-family}

For each integer \(m>2\), let
\[
G_m=\langle a,b,c,d\mid [a^m,b^3]=[c^m,d^3]\rangle,
\qquad [x,y]=x^{-1}y^{-1}xy .
\]
Both words have trivial abelianization in their respective free factors.
In particular, neither is a nonzero power of a free generator in any
basis of its factor, as required on one side in the earlier
formula \cite{liriano1998}. Write
\(X_\varepsilon=\{(A,B)\in M^2:[A^m,B^3]=\varepsilon I\}\).
The two word maps are copies of the same map, so
\(S_\varepsilon=X_\varepsilon\times X_\varepsilon\) and \(d_0=9\).

\noindent\textbf{Dimension.}
Let \(D_r=\{U\in M: U^r=\pm I,\ U\ne\pm I\}\).
It is the disjoint union of \(r-1\) closed conjugacy classes, each
isomorphic to \(Q\). Indeed, \(U^{2r}=I\), and the \(2r\)-th roots of
unity other than \(\pm1\) form \(r-1\) reciprocal pairs.
Let \(C=\{(A,B)\in M^2:AB=BA\}\) and put
\(V=D_m\times M\), \(W=M\times D_3\). Then
\[
X_+=C\cup V\cup W .
\]
To see this when both powers are noncentral, Cayley--Hamilton writes
\(A^m\) as a linear combination of \(I,A\) with nonzero coefficient
of \(A\), and likewise for \(B^3\). Thus \(A^m\) and \(B^3\) commute
precisely when \(A\) and \(B\) commute. When either power is central,
the pair belongs to \(V\cup W\) or one of the matrices is itself central
and the pair lies in \(C\). The centralizer of a noncentral matrix has
dimension one. Projecting \(C\) onto its first factor therefore gives
\(\dim C=4\), including the two three-dimensional fibers over \(\pm I\).
It follows that \(\dim X_+=5\).

In \(X_-\), the matrices \(U=A^m\) and \(T=B^3\) anticommute.
Each is conjugate to its negative and hence has trace zero.
The matrix \(U\) ranges over the two-dimensional trace-zero class.
In an eigenbasis of \(U\) the possible \(T\)'s are precisely the antidiagonal matrices of determinant
one, a one-dimensional family. Every \(m\)-th root of \(U\) lies in its
centralizer, a one-dimensional torus in which \(U\) has exactly \(m\)
such roots. Likewise, \(T\) has three cube roots. Thus
\(\dim X_-=3\), and Theorem~\ref{thm:dimension-formula} gives
\[
\dim S_+=10,\qquad \dim S_-=6,\qquad
\dim R(G_m)=\max\{9,10,6\}=10 .
\]

The five-dimensional components of \(X_+\) are precisely the \(m-1\)
components of \(V\) and the two components of \(W\). Taking their
products in \(S_+=X_+\times X_+\) gives \((m+1)^2\) components of
dimension ten. These exhaust the ten-dimensional components of \(R(G_m)\),
since \(\dim S_-=6\) and the closure of the noncentral part has dimension
nine by Lemma~\ref{lem:noncentral-closure}. None contains a faithful representation. Indeed, the
generators have infinite order by abelianization, whereas at least one
generator has image of finite order on each of these components.

\noindent\textbf{Singularities.}
Choose conjugacy classes \(J\subset D_m\) and \(K\subset D_3\).
Put \(E=J\times M\) and \(F=M\times K\). The intersection of the two
distinct components \(E\times E\) and \(F\times E\) of \(S_+\) is
\((J\times K)\times E\), of dimension nine. At every point of this
intersection \(S_+\) is singular and the local dimensions of \(S_+\)
and \(R(G_m)\) are both ten. Theorem~\ref{thm:central-fiber-singularities} places the entire intersection
in \(\operatorname{Sing}(R(G_m))\). Since a reduced complex variety
is smooth on a dense open subset of every component, we obtain
\[
\dim\operatorname{Sing}(R(G_m))=9 .
\]

\noindent\textbf{Integral homology.}
Use integer coefficients. The pieces of \(V\sqcup W\) consist of
\(m+1\) copies of \(Q\times M\) up to interchanging factors, and
\(V\cap W\) is a disjoint union of \(2(m-1)\) copies of \(Q\times Q\).
Since \(Q\simeq S^2\) and \(M\simeq S^3\), the Mayer--Vietoris
sequence of Lemma~\ref{lem:closed-mayer-vietoris} gives
\[
0\longrightarrow\mathbb Z^{m+1}\longrightarrow H_5(V\cup W)
\longrightarrow\mathbb Z^{2(m-1)}\longrightarrow0 .
\]
The sequence splits because its quotient is free. Moreover,
\(C\cap V\) and \(C\cap W\) both have dimension three, since the
partner of a matrix in \(D_m\) or \(D_3\) ranges over its one-dimensional
centralizer. Lemmas~\ref{lem:affine-homology} and~\ref{lem:closed-mayer-vietoris} now show that adjoining \(C\) to \(V\cup W\) induces an
isomorphism in degree five. Hence \(H_5(X_+)\cong\mathbb Z^{3m-1}\).

By Lemma~\ref{lem:affine-homology}, \(H_k(X_+)=0\) for \(k>5\), and \(H_{10}(S_-)=0\).
The K\"unneth theorem \cite[Section 3.B]{hatcher2002} gives
\(H_{10}(S_+)\cong H_5(X_+)\otimes H_5(X_+)\), since each possible
torsion term involves the free group
\(H_5(X_+)\) or a vanishing group. Since \(10>d_0\), Theorem~\ref{thm:central-fiber-homology} yields
\[
H_{10}(R(G_m);\mathbb Z)\cong\mathbb Z^{(3m-1)^2}.
\]
In degree nine the theorem gives an injection from the homology of the
central fibers. Since group isomorphisms induce isomorphisms of
representation varieties and \((3m-1)^2\) increases strictly with \(m\),
the groups \(G_m\) are pairwise nonisomorphic.

\Needspace{5\baselineskip}
\begin{remark}[Fully residually free doubles]
Write \(w=[a^m,b^3]\) in \(F_2=\langle a,b\rangle\).
Then \(G_m\) is the double \(F_2*_{\langle w\rangle}F_2\).
The cyclically reduced word \(a^{-m}b^{-3}a^mb^3\) cannot be a proper
power, since the adjacent letters \(ab\) occur just once in the cyclic
word. Thus \(\langle w\rangle\) is maximal cyclic. It follows from the doubles
criterion \cite[Corollary~3.6]{champetierGuirardel}, based on Gilbert
Baumslag's lemma on large powers \cite[Proposition~1]{baumslag1962},
that \(G_m\) is fully residually free. Given finitely many words in \(a,b,c,d\) and their inverses
representing pairwise distinct elements \(g_1,\ldots,g_r\) of \(G_m\),
there is a homomorphism \(\varphi:G_m\to F_2\) for which
\(\varphi(g_1),\ldots,\varphi(g_r)\) are pairwise distinct.

On \(F_2^4\) we use the coefficient-free Zariski topology.\footnote{Here
\(F_2\) is the free group of rank two. The closed sets are arbitrary
intersections of finite unions of solution sets of word equations
\(u(x_1,x_2,x_3,x_4)=1\). The variables range over \(F_2\), and the
identity is the only group element allowed as a constant
\cite[\S4.1]{dmrUnification}.}
In this topology the solutions of \([a^m,b^3]=[c^m,d^3]\) form an
irreducible algebraic set with coordinate group \(G_m\)
\cite[Theorem~4.15]{dmrUnification}.
Indeed, every nonidentity element of \(G_m\) survives under some such
homomorphism, so the radical imposes no further relations. If finitely
many proper algebraic subsets covered the solution set, we could choose
for each one a word equal to \(1\) there but nontrivial in \(G_m\).
A single homomorphism keeping all these words nontrivial would give
a solution outside their union. The same equation over
\(\mathrm{SL}_2(\mathbb C)\) gives the reducible variety \(R(G_m)\)
with a nine-dimensional singular locus. Thus full residual freeness
guarantees neither irreducibility nor smoothness of the complex
representation variety.
\end{remark}

\Needspace{6\baselineskip}
\begin{proposition}[successive singular loci of the doubles]\label{prop:singular-loci-of-doubles}
For each integer \(m>2\), let
\(G_m=\langle a,b,c,d\mid[a^m,b^3]=[c^m,d^3]\rangle\) and put
\(R_m=\operatorname{Hom}(G_m,\mathrm{SL}_2(\mathbb C))\).
Then \(\operatorname{Sing}^2(R_m)\) has dimension eight, and
\(\operatorname{Sing}^3(R_m)\) has dimension six or seven.
The latter has at least \(4(m-1)^2\) irreducible components of dimension six.
\end{proposition}

\begin{proof}
We exhibit \(4(m-1)^2\) smooth points of the third singular locus
and use the traces of the four generators to distinguish the components
containing them. For \(1\leq j<m\) and \(\epsilon=\pm1\), put
\[
\lambda_j=e^{\pi i j/m},\qquad
A_j=\left(\begin{smallmatrix}\lambda_j&0\\0&\lambda_j^{-1}\end{smallmatrix}\right),
\qquad B_\epsilon=\left(\begin{smallmatrix}0&-1\\1&\epsilon\end{smallmatrix}\right).
\]
Since \(A_j^m=(-1)^jI\) and \(B_\epsilon^3=-\epsilon I\), each point
\(P=(A_j,B_\epsilon,A_k,B_\delta)\) lies in \(S_+\).
Here \(j,k\) and the two signs vary independently.

\emph{Local equations at \(P\).}
Write \(T_0=T-\frac12\operatorname{tr}(T)I\). Near \(I\) the traceless
part gives local analytic coordinates on \(M\), since its differential
at \(I\) is the identity on \(\mathfrak{sl}_2\).
Put \(f_0=0,\ f_1=1,\ f_{r+1}(z)=zf_r(z)-f_{r-1}(z)\).
By Cayley--Hamilton,
\(A^r=f_r(\operatorname{tr}A)A-f_{r-1}(\operatorname{tr}A)I\).
Since \(f_r\) has degree \(r-1\) for \(r\geq1\), the identity
\(f_r(2\cos\theta)=\sin(r\theta)/\sin\theta\) for \(\sin\theta\ne0\)
shows that its roots \(2\cos(j\pi/r)\), \(1\leq j<r\), are simple.

Set \(s=f_m(\operatorname{tr}A)\) and \(t=f_3(\operatorname{tr}B)\).
Our convention for commutators gives
\[
[A^m,B^3]-I=A^{-m}B^{-3}(A^mB^3-B^3A^m)
=st\,A^{-m}B^{-3}(AB-BA).
\]
Thus the traceless part of the word map is \(stL\), where
\(L=(A^{-m}B^{-3}(AB-BA))_0\).
Since \(A_jB_\epsilon-B_\epsilon A_j=-(\lambda_j-\lambda_j^{-1})H\),
where \(H=\left(\begin{smallmatrix}0&1\\1&0\end{smallmatrix}\right)\),
\(L\) is a nonzero multiple of \(H\) at each chosen pair.
In a fixed basis beginning with \(H\), write
\(L=h(1,r_1,r_2)\) locally, with \(h\) nonvanishing.

The four functions \(s,t,r_1,r_2\) have independent differentials
at \((A_j,B_\epsilon)\). Indeed, the trace differential
\(AX\mapsto\operatorname{tr}(AX)\), \(X\in\mathfrak{sl}_2\), is
nonzero at every nonscalar \(A\). Simplicity of the roots therefore
gives independence of \(ds,dt\). Simultaneous conjugation fixes \(s,t\)
and conjugates \(L\). As \(X\) ranges over \(\mathfrak{sl}_2\),
the matrices \(XH-HX\) span a complement to \(\mathbb C H\).
Hence \(dr_1,dr_2\) are independent even on the common kernel of
\(ds,dt\).

We may consequently use \(x=sh,\ y=t,\ r_1,r_2\) as four local
coordinates. In these coordinates the word map reads \(xy(1,r_1,r_2)\).
For the second pair it reads \(uv(1,r'_1,r'_2)\) in the same target
coordinates. Putting \(p_i=r_i-r'_i\) and equating the two triples
gives an isomorphism of reduced analytic germs
\[
(R_m,P)\cong(\mathbb C^6,0)\times(Y,0),\qquad
Y=\mathcal V(xy-uv,\,xy p_1,\,xy p_2)\subset\mathbb C^6,
\]
where \(\mathcal V\) denotes the common zero set. The six free coordinates
are \(r'_1,r'_2\) and two further coordinates from each pair.\footnote{One may complete the indicated regular functions
to local coordinates using matrix entries. The resulting map is
\'etale near \(P\) by the Jacobian criterion. Equality of the traceless
parts implies equality of the two commutators on the open set where the
sum of their traces is nonzero, since their determinants agree.
Thus the same equations also give an \'etale local description.
\'Etale maps remain \'etale after base change. At a point \(x\) and its image \(y\),
the local rings have the same dimension. The local ring at \(x\) is
regular if and only if the local ring at \(y\) is regular, and the same
equivalence holds for reducedness
\cite[Tags \stackstag{039S}, \stackstag{025N}, and \stackstag{025O}]{stacksProject}. It follows inductively that taking the
reduced singular locus commutes with this change of coordinates.
By the holomorphic inverse function theorem, the ambient coordinate map
is a local biholomorphism at \(P\), and its restriction to \(R_m\) gives
the displayed isomorphism of reduced complex analytic germs.}

\emph{Successive intersections.}
In \(\mathbb C^4_{x,y,u,v}\) let \(\Pi=\mathcal V(xy,uv)\), the union
of four coordinate planes, and let \(\Lambda\) be the union of the four
coordinate axes. Write \(T=\mathbb C^2_{p_1,p_2}\). Then
\[
Y=(\Pi\times T)\cup\bigl(\mathcal V(xy-uv)\times\{0\}\bigr).
\]
The second term is a quadric cone, irreducible since \(xy-uv\) has
rank four, and singular only at its vertex. This component also contains
points with \(xy\ne0\), so studying the central fiber alone would miss it.

The singular locus of a reduced variety is the union of the singular
loci of its irreducible components and their pairwise intersections.
Indeed, a regular local ring is a domain, and away from the intersections
only one component is present. The pairwise intersections of the planes
of \(\Pi\) have union \(\Lambda\). The cone meets \(\Pi\times T\)
along \(\Pi\times\{0\}\), which contains its vertex. Hence
\[
\begin{aligned}
\operatorname{Sing}(Y)&=(\Lambda\times T)\cup(\Pi\times\{0\}),\\
\operatorname{Sing}^2(Y)&=(\{0\}\times T)\cup(\Lambda\times\{0\}),\\
\operatorname{Sing}^3(Y)&=\{0\}.
\end{aligned}
\]
For the second equality, the four components of \(\Lambda\times T\)
intersect pairwise along \(\{0\}\times T\). The remaining intersections have union
\(\Lambda\times\{0\}\). The five smooth components in the second
line meet only at the origin.

Taking a product with \(\mathbb C^6\) commutes with taking the reduced
singular locus and adds six to the local dimension. Thus at \(P\)
the successive singular loci have dimensions \(9,8,6\), and the third
is smooth. Globally the dimension drops by at least one at each step
as long as the locus is nonempty. Since \(\dim R_m=10\), this proves
the dimension assertions.

\emph{Counting components.}
Let \(Z\) be the unique irreducible component of
\(\operatorname{Sing}^3(R_m)\) through \(P\). It has dimension six.
On the germ of \(Z\) at \(P\) we have \(x=y=u=v=0\), so each of the
four traces takes values in a finite set. By continuity, the trace
quadruple equals its value at \(P\) on a Euclidean-open neighborhood
of \(P\) in \(Z\). Since the four trace functions are regular, the locus
in \(Z\) with this quadruple is Zariski closed. It contains that
neighborhood, which is Zariski dense in the irreducible complex variety
\(Z\) \cite[Ch.~15, Proposition~15.2]{milneAG}. Hence the trace
quadruple is constant on all of \(Z\), with value
\[
\bigl(2\cos(j\pi/m),\,\epsilon,\,2\cos(k\pi/m),\,\delta\bigr).
\]
The \(4(m-1)^2\) distinct quadruples give as many distinct components.
\end{proof}

The fourth singular locus is empty near each of the points used in
the proof. The argument leaves open whether it is empty globally and
whether the third singular locus has a component of dimension seven.

\subsection{\textit{Seven-dimensional central fibers}}
\label{example-seven}

Let \(G=\langle a,b,c\mid b^3[a,b^3]=c^5\rangle\).
Theorem~\ref{thm:dimension-formula} recovers the dimension computed by
Clement and Liriano \cite{clementLiriano2010}.
Put \(X_\varepsilon=\{(A,B):B^3[A,B^3]=\varepsilon I\}\),
\(Y_\varepsilon=\Omega_5^\varepsilon\), and
\(S_\varepsilon=X_\varepsilon\times Y_\varepsilon\).
The inclusion \(M\times\Omega_3^\varepsilon\subseteq X_\varepsilon\)
gives \(\dim X_\varepsilon\ge5\). Since \(X_\varepsilon\) is a
proper closed subset of the irreducible six-dimensional variety \(M^2\),
equality holds. Thus Theorem~\ref{thm:dimension-formula} gives
\[
\dim X_\pm=5,\qquad \dim S_\pm=7,\qquad
\dim R(G)=\max\{6,7,7\}=7.
\]

We can also compute the homology supplied by Theorem~\ref{thm:central-fiber-homology}.
Set \(T=B^3\). The left-fiber equation becomes
\(TA=\varepsilon AT^2\), so \(A^{-1}TA=\varepsilon T^2\)
and \(T\) is conjugate to \(\varepsilon T^2\). Writing
\(\tau=\operatorname{tr}T\), we obtain \(\tau=\varepsilon(\tau^2-2)\)
by taking traces, hence \((\tau-2\varepsilon)(\tau+\varepsilon)=0\).
For \(\beta=\operatorname{tr}B\), this says
\[
(\beta-2\varepsilon)(\beta+\varepsilon)^2
(\beta^3-3\beta+\varepsilon)=0.
\]
Consequently \(\beta=-\varepsilon\) defines an open-and-closed
piece \(M\times Q\) of \(X_\varepsilon\).
The complement has dimension at most three: if \(T\) is noncentral,
the possible \(B\)'s have dimension two and the solutions for \(A\)
form a coset of its one-dimensional centralizer; if \(T\) is central,
the remaining case is \(B=\varepsilon I\), with \(A\) arbitrary.

It follows that \(S_\varepsilon\) has two open-and-closed pieces
isomorphic to \(M\times Q\times Q\), and its complement is affine
of dimension at most five. Lemma~\ref{lem:affine-homology} and the K\"unneth theorem
\cite[Section 3.B]{hatcher2002} therefore give
\(H_7(S_\varepsilon;\mathbb Z)\cong\mathbb Z^2\) and
\(H_6(S_\varepsilon;\mathbb Z)=0\). Since \(7>6\), Theorem~\ref{thm:central-fiber-homology} yields
\[
H_7(R(G);\mathbb Z)\cong\mathbb Z^4.
\]
Each generator is represented by \(S^3\times S^2\times S^2\),
two in each central fiber. The zero source in degree six does not
determine \(H_6(R(G);\mathbb Z)\). These seven-dimensional pieces
are smooth and open and closed in their central fibers, so they supply
no nonempty singular family for Proposition~\ref{prop:full-dimensional-components}.

\subsection{\textit{A singularity bound and successive singular loci}}
\label{example-H}

The group \(H=\langle a,b,c\mid a^2b^3=c^5\rangle\) is the \(m=2\)
member of the family \(P_m=\langle a,b,c\mid a^2b^3=c^{2m+1}\rangle\),
\(m\geq2\), of parafree groups of rank two and deviation one.\footnote{See
\cite[Proposition~1 in the preprint]{liriano2007}.}
For the upper triangular subgroup \(B_2\subset M\), the regular locus of
\(\operatorname{Hom}(P_m,B_2)\) has third Betti number \(16m\), which
distinguishes these groups up to isomorphism
\cite[Theorem~1 and Remark~13]{liriano2026}. For \(H\) this gives \(32\).

We now study the successive singular loci of \(R(H)=\operatorname{Hom}(H,M)\).
Write \(X_\varepsilon=\{(A,B):A^2B^3=\varepsilon I\}\) and
\(Y_\varepsilon=\Omega_5^\varepsilon\).
For the positive sign, put
\[
Z=\{(A,B):\operatorname{tr}A=0,\ \operatorname{tr}B=1\},
\qquad K=\{(A,B)\in X_+:AB=BA\}.
\]
Then \(X_+=Z\cup K\). Indeed, if \(T=A^2=B^{-3}\) is noncentral,
its centralizer is abelian, so \(A,B\) commute. If \(T=I\),
then \(A=\pm I\). If \(T=-I\), either \(B=-I\), or
\(\operatorname{tr}A=0\) and \(\operatorname{tr}B=1\).
Here \(Z\cong Q^2\) has dimension four, whereas
\(P\mapsto(P^3,P^{-2})\) identifies \(M\) with \(K\), with
inverse \((A,B)\mapsto AB\). Thus \(Z,K\) are the two irreducible
components of \(X_+\). The map \((A,B)\mapsto(A,-B)\) identifies
\(X_+\) with \(X_-\). Theorem~\ref{thm:dimension-formula} now gives
\[
\dim X_\pm=4,\qquad \dim S_\pm=6,\qquad
\dim R(H)=\max\{6,6,6\}=6.
\]

The intersection \(N=Z\cap K\) is the disjoint union of two
two-dimensional simultaneous-conjugation orbits: the eigenvalues of
\(B\) can be assigned to the two eigenlines of \(A\) in two ways.
Since two distinct components meet there,
\(N\subseteq\operatorname{Sing}(X_+)\).
Choose either noncentral component \(Y_0\cong Q\) of \(Y_+\).
Then \(Z\times Y_0\) is a component of \(S_+\) of dimension
\(6=\dim R(H)\), so Proposition~\ref{prop:full-dimensional-components} gives
\[
N\times Y_0\subseteq\operatorname{Sing}(R(H)),\qquad
\dim\operatorname{Sing}(R(H))\ge4.
\]
The component \(Z\) is smooth; the singular points used here arise
where it meets \(K\). Here \(D=d_0=6\), and Theorem~\ref{thm:central-fiber-homology} gives
\[
\mathbb Z^4\cong H_6(S_+;\mathbb Z)\oplus H_6(S_-;\mathbb Z)
\hookrightarrow H_6(R(H);\mathbb Z).
\]
Indeed, Mayer--Vietoris for \(X_+=Z\cup K\), with
\(Z\simeq S^2\times S^2\), \(K\simeq S^3\), and
\(N\simeq S^2\sqcup S^2\), gives \(H_4(X_+;\mathbb Z)\cong\mathbb Z\).
The same holds for \(X_-\). Since \(Y_\pm\cong\{*\}\sqcup Q\sqcup Q\),
the K\"unneth theorem and Lemma~\ref{lem:affine-homology} give
\(H_6(S_\pm;\mathbb Z)\cong\mathbb Z^2\).

The singular locus of \(R(H)\) has dimension five. To describe it explicitly, write
\(U^\circ:=U-\tfrac12\operatorname{tr}(U)I\) for the traceless part of
\(U\in M\), and put
\(\beta=\operatorname{tr}B\) and \(\gamma=\operatorname{tr}C\).
Then
\begin{equation}
\operatorname{Sing}(R(H))=
\left\{(A,B,C)\in M^3:
\begin{array}{l}
\operatorname{tr}A=0,\quad \beta^2=1,\quad
\gamma^2+\beta\gamma-1=0,\\
\dim_{\mathbb C}\operatorname{span}_{\mathbb C}\{A^\circ,B^\circ,C^\circ\}\le2
\end{array}\right\}.
\label{H-first-singular-locus}
\end{equation}
To prove this, let \(P_r:M\longrightarrow M\), \(P_r(U)=U^r\), for
\(r\ge1\). For \(X\in\mathfrak{sl}_2(\mathbb C)\), put
\(\operatorname{Ad}_U(X):=UXU^{-1}\).
Right translation identifies \(X\) with the tangent vector \(XU\) at
\(U\), and sends a tangent vector at \(U^r\) to its product with
\(U^{-r}\). Under these identifications the differential is
\[
L_{r,U}(X):=(dP_r)_U(XU)\,U^{-r}
=\sum_{j=0}^{r-1}U^jXU^{-j}.
\]
This operator is invertible unless \(U\) is noncentral with
\(U^r\) central; in that case its image is \(\mathbb C U^\circ\).
This follows from its eigenvalues for semisimple \(U\); for central
or nonsemisimple \(U\), all eigenvalues are \(r\).
If any of the three power differentials is invertible, the relation
differential is surjective. Otherwise \(A^2,B^3,C^5\) are central, so
the adjoint factors in the differential of \(A^2B^3C^{-5}\) act trivially,
and inversion of \(C^5\) only negates its contribution. The image is
therefore \(\operatorname{span}_{\mathbb C}\{A^\circ,B^\circ,C^\circ\}\),
as in \eqref{H-first-singular-locus}. Cayley--Hamilton gives the displayed
trace conditions, which imply \(A^2B^3=C^5=\beta I\).

There are four disjoint trace choices \((\beta,\gamma)\). On each,
applying \(\iota^{-1}\) to the traceless parts gives vectors with
nonzero values of the quadratic form \(q\). Rescaling these vectors
identifies the rank-at-most-two locus with
\[
\mathcal X=\{(u,v,w)\in Q^3:\Delta(u,v,w)=0\},
\qquad \Delta(u,v,w):=\det[\,u\ v\ w\,],
\]
where the vectors are the columns of the determinant.
This is a nonempty hypersurface of dimension five, so the critical
locus of the representation equations has dimension five.

The relation gives locally three equations in the smooth
nine-dimensional variety \(M^3\). Hence every irreducible component of
\(R(H)\) has dimension at least six. Since Theorem~\ref{thm:dimension-formula} gives
\(\dim R(H)=6\), every component has dimension exactly six. The
equations therefore define a local complete intersection, which is
Cohen--Macaulay. Since the critical locus has dimension five, every
component is generically smooth. The complete intersection is thus
generically reduced and satisfies \(S_1\), so it is reduced
\cite[Tag~\stackstag{031R}]{stacksProject}. The Jacobian criterion now
identifies the critical locus in \eqref{H-first-singular-locus} with
\(\operatorname{Sing}(R(H))\), of dimension five.

We next compute \(\operatorname{Sing}(\mathcal X)\).
If \(d_u\Delta\) vanishes on the tangent
space of \(Q\) at \(u\), then \(d_u\Delta=\lambda\,dq_u\).
Evaluation at \(u\) gives \(0=2\lambda\), since \(\Delta=0\) and
\(q(u)=1\). The same argument in the other variables shows that all
cofactors vanish. Thus the singular points have rank at most one.
Because \(q(u)=q(v)=q(w)=1\), they are exactly
\[
(u,v,w)=(u,\sigma u,\tau u),\qquad
u\in Q,\quad (\sigma,\tau)\in\{1,-1\}^2.
\]
These four surfaces are smooth and pairwise disjoint. The hypersurface
\(\mathcal X\) is smooth at rank-two points and its critical locus
has dimension two, so the same reducedness criterion applies.
Taking account of the four trace choices proves
\[
\operatorname{Sing}^2(R(H))\cong\bigsqcup_{j=1}^{16}Q,\qquad
\dim\operatorname{Sing}^2(R(H))=2,\qquad
\operatorname{Sing}^3(R(H))=\varnothing.
\]
Equivalently, the second singular locus consists of the pairwise
commuting triples in \(\operatorname{Sing}(R(H))\).
Since \(Q\simeq S^2\), homotopy invariance and homology of disjoint
unions \cite[Section 2.1]{hatcher2002} give
\[
H_k(\operatorname{Sing}^2(R(H));\mathbb Z)\cong
\begin{cases}
\mathbb Z^{16},& k=0,2,\\
0,& \text{otherwise}.
\end{cases}
\]
The sixteen components each contribute one degree-two class; all these
homology groups are torsion-free.

For comparison, \(R(F_2)\cong M\times M\) is irreducible,
nonsingular, and six-dimensional, and componentwise matrix
multiplication gives it an algebraic group structure. Polar
decomposition gives \(R(F_2)\simeq S^3\times S^3\), and hence
\[
H_0(R(F_2);\mathbb Z)\cong H_6(R(F_2);\mathbb Z)\cong\mathbb Z,
\qquad H_3(R(F_2);\mathbb Z)\cong\mathbb Z^2,
\]
with all other integral homology groups zero. Thus their sixth homology
groups differ. Since \(R(H)\) is singular, it admits no algebraic group
structure.\footnote{For the homology calculation,
apply the K\"unneth theorem \cite[Section 3.B]{hatcher2002} to
\(S^3\times S^3\). Every algebraic group over \(\mathbb C\)
is smooth; see
\cite[Tag~\stackstag{047N}]{stacksProject}.}

\subsection{\textit{The (3,5) torus-knot group}}
\label{example-torus}

Let \(T=\langle a,b\mid a^3=b^5\rangle\).
Its central fibers are \(S_\varepsilon=\Omega_3^\varepsilon\times
\Omega_5^\varepsilon\). The root-variety description above gives
\[
S_\varepsilon\cong\{*\}\sqcup\bigsqcup_{j=1}^{3}Q
\sqcup\bigsqcup_{j=1}^{2}(Q\times Q),\qquad
\dim R(T)=\dim S_+=\dim S_-=4>3.
\]
The dimension also follows from the earlier torus-knot calculation
\cite{liriano1999}. Each central fiber has
\(H_4(S_\varepsilon;\mathbb Z)\cong\mathbb Z^2\), contributed
by its two copies of \(Q\times Q\simeq S^2\times S^2\).
Theorem~\ref{thm:central-fiber-homology} therefore yields
\[
H_4(R(T);\mathbb Z)\cong\mathbb Z^4.
\]
The four degree-four classes are carried by the central fibers, two
by each. Here \(H_3(S_\varepsilon;\mathbb Z)=0\); the degree-three
injectivity assertion does not determine \(H_3(R(T);\mathbb Z)\).

The calculations above use matrix identities and earlier root-variety
results. They also lend themselves to short exact dimension checks
in SageMath \cite{sageReference}, by forming the polynomial ideals
of the separate word fibers. For Proposition~\ref{prop:singular-loci-of-doubles} one can check the
successive intersections in just six variables over \(\mathbb Q\).
The five component ideals of \(Y\) are
\((p_1,p_2,xy-uv)\) and \((a,b)\) for
\(a\in\{x,y\}\), \(b\in\{u,v\}\).
Their intersection has generators \(xy-uv,xy p_1,xy p_2\).
After the first singular-locus step all components are coordinate
spaces, so Gr\"obner basis calculations with sums and intersections
of their ideals suffice for the remaining steps.

\section*{Acknowledgments}

I thank the late Fields Medalist Vladimir Voevodsky for drawing my attention, more than a decade ago, to the use of computers in exploring mathematical ideas and proofs; he foresaw many of today’s developments years ahead of his time. 

This paper was typeset with assistance from OpenAI’s tools, which were also utilized in discussing its preparation and mathematical significance. All relevant conclusions were repeatedly checked in SageMath via Jupyter Notebook running on a Linux laptop, building on intuition gained from earlier SageMath experiments that led to this generalization of the 1998 dimension formula. Literature searches were conducted with Google Gemini and subsequently verified for complete accuracy and absence of errors with assistance from OpenAI. Suggestions by Anthropic were reviewed and validated in SageMath prior to adoption; Anthropic also assisted in the 5th audit of this paper, and in helping remove redundancies in the notation. Many ideas were left out from this exposition in order to keep this paper short, naive, and to the point, but some will be revisited in future communications. The author takes complete responsibility for every one of the conclusions in this paper.

\medskip
\noindent\begin{minipage}{\linewidth}
\centering\small
Foro Cultural 81\\
Centro Hist\'orico\\
Guanajuato, M\'exico 36000\\
SAL21458@Yahoo.com
\end{minipage}

\end{document}